\documentclass[11pt,a4paper]{article}
\usepackage[T1]{fontenc}
\usepackage{lmodern}
\usepackage{amsmath,amssymb,amsthm,booktabs}
\usepackage[margin=28mm]{geometry}
\usepackage[protrusion=true,expansion=true]{microtype}
\usepackage[hidelinks]{hyperref}
\usepackage{url}
\newtheorem{theorem}{Theorem}
\newtheorem{lemma}[theorem]{Lemma}
\newtheorem{corollary}[theorem]{Corollary}
\theoremstyle{definition}
\newtheorem{definition}[theorem]{Definition}

\newcommand{\ord}{\operatorname{ord}}
\newcommand{\N}{\mathbb{N}}
\newcommand{\Z}{\mathbb{Z}}
\newcommand{\T}{T_{a,b}}
\title{Three is a Magic Number: \\Minimum-budget coalescence in generalised Collatz maps -\\the exceptional case of multiplier three}
\author{Russell Beale\\School of Computer Science, University of Birmingham\\Edgbaston, Birmingham, B15 2YY, UK\\R.Beale@bham.ac.uk}

\date{9 December 2026}
\begin{document}
\maketitle
\begin{abstract}
One way of understanding the Collatz map is to ask how it differs from maps with similar arithmetic rules. We examine this question through coalescence: the point at which two initially distinct integer trajectories meet. We consider first synchronous meetings for which both trajectories have used the same number of odd steps and the same number of even steps, and ask how many odd steps can precede such a meeting when the number of pure halvings is minimised. For the generalised shortcut map with odd multiplier $a\geq3$ and additive constant $b=\pm1$, the minimum number of pure halvings is $h=\ord_a(2)$. At this budget, we characterise all primitive merging parity-word pairs by a recurrence on positive integer carries with non-increasing power-of-two targets. For $a=3$, the recurrence has an integer fixed point and primitive mergers exist for every positive odd-step count. For each odd $a\geq5$, it cannot reach a fixed point, and the odd-step count is bounded by $1+(h+1)\lfloor\log_a(2^h-1)\rfloor$. A sharper bound follows by separating growth in the binary valuation of the transformed carry from its numerical contraction. The distinction depends on minimising the budget: explicit constructions exhibit unbounded primitive odd-step counts for larger multipliers at higher fixed budgets. The principal arithmetic results are formalised in Lean 4. The classification identifies an arithmetic distinction between multiplier three and its neighbours, without implying universal convergence of the Collatz map.
\end{abstract}

\noindent\textbf{Keywords:} Collatz map; coalescence; three; parity words; multiplicative order; integer carries; formal verification.

\section{Introduction}
A difficulty in studying the Collatz conjecture is deciding which features of its arithmetic are essential. The rule is simple: an even integer is divided by two, and an odd integer is multiplied by three and increased by one. Since the latter operation always produces an even integer, it is convenient to combine it with the subsequent halving. The resulting shortcut map has the same question of convergence to one. Much of the difficulty of the conjecture lies in the interaction between the branches: successive halvings decrease a value, but successive odd steps may increase it considerably. An account of the typical balance between these operations does not, by itself, account for every trajectory. This distinction is apparent in the stopping-time literature, beginning with Terras \cite{terras1976}.

One approach is to compare the familiar map with others formed by replacing three by a larger odd integer, while keeping the remaining operations unchanged. Such maps need not have the same convergence properties, and a difference in behaviour is not necessarily evidence of a particular mechanism: what we seek is a property that can be defined and analysed for the whole family, and which distinguishes the usual Collatz map within it. Here we consider a relationship between trajectories rather than the behaviour of a single trajectory: their coalescence.

Why might coalescence matter? Suppose that a least positive counterexample to the Collatz conjecture exists. Its trajectory cannot reach any smaller positive integer, since every such integer reaches one. Nor can its trajectory acquire a common future with that of a smaller starting integer. The second condition does not require the counterexample's own values to decrease below its starting value. To see the distinction, consider the trajectories of 14 and 15 under the shortcut map:
\[
\begin{array}{c|rrrrrrr}
\text{Step} &0&1&2&3&4&5&6\\\hline
\text{Start at 14}&14&7&11&17&26&13&20\\
\text{Start at 15}&15&23&35&53&80&40&20
\end{array}
\]
At the sixth iteration both trajectories reach 20. Their futures are identical, although all six subsequent values of the trajectory starting at 15 exceed its initial value. It is enough, therefore, to establish that the trajectory of 14 reaches one. The example is familiar in the literature on equal stopping times \cite{ladue2018}. What is interesting for our purposes is that the two trajectories have each used the odd branch four times and the even branch twice, but in different orders. We refer to this as \emph{matched-count coalescence}.

Coalescence in the ordinary Collatz map has been studied extensively in connection with equal heights and stopping times. Garner \cite{garner1985} identified families of consecutive integers with common futures, and Gao \cite{gao1993} investigated their prevalence. Elia and Tucker \cite{elia2015} showed that the patterns underlying such families are not exhausted by Garner's proposed unrestricted classification. More recent work considers balanced coalescence and its distribution in generalised maps \cite{petojevic2026,duran2026,leen2026}. These studies motivate a more constrained question: what structure becomes visible if we minimise one of the resources used by a merging pair?

We distinguish odd steps (multiplication by an odd integer, addition or subtraction of one, and division by two) from pure halvings, which apply only to even inputs. Two trajectories using the same numbers of both branches have the same multiplicative coefficient when written as affine functions of their respective starting values. Their different orders of operation, however, produce different additive terms. It is this difference that allows distinct starting values to acquire the same endpoint. We call the number of pure halvings the even-step budget. The budget does not count the halving incorporated in each odd step.

There are two parts to the question. First, for a given odd multiplier, what is the smallest budget that permits any matched-count merger? Second, if that budget is fixed at its minimum, how long can the two trajectories remain distinct as further odd operations are introduced? The first synchronous meeting is important here. Once two trajectories have met, appending shared operations can create arbitrarily long words without changing the original merger. We exclude this possibility by requiring a primitive merger, that is, a meeting at which the trajectories first agree at the same iteration.

The minimum budget has a simple arithmetic description. It is the multiplicative order of two modulo the multiplier: for three it is two, since $2^2\equiv1\pmod3$; for five it is four; and for seven it is three. The behaviour at that minimum is less obvious. For multiplier three there are primitive mergers with arbitrarily many odd operations and just two pure halvings. For every larger odd multiplier, the number of odd operations before a primitive merger at the minimum budget is bounded. This is not a statement about a single pair that never meets: different starting values realise the different finite words. It is a statement about the structure of the family of all merging trajectories.

\begin{table}[htbp]
\centering
\caption{Selected minimum budgets and maximum primitive odd-operation counts at those budgets. The infinite entry follows from the proof; finite entries are evaluated using the exact classification in Section~\ref{sec:carry}.}
\label{tab:opening}
\begin{tabular}{@{}rrr@{}}
\toprule
Multiplier & Minimum pure halvings & Maximum odd operations \\
\midrule
3 & 2 & unbounded\\
5 & 4 & 1\\
7 & 3 & 1\\
9 & 6 & 2\\
11 & 10 & 2\\
13 & 12 & 2\\
\bottomrule
\end{tabular}
\end{table}

The reason for the distinction is that the extremal budget constrains the shape of the two parity words. Their remaining degrees of freedom can be expressed as a sequence of integer carries, with a particularly useful interpretation as contraction towards successive power-of-two targets. In the multiplier-three case an admissible integer fixed point can be maintained; for larger multipliers the target cannot be attained. This provides both a classification of the admissible words and a bound on their length. We develop the classification in Sections~\ref{sec:carry}--\ref{sec:bounds}, consider examples and the effect of relaxing the budget, and relate the resulting arithmetic to the wider coalescence literature. The relevance to the original conjecture is in identifying how two trajectories can become equivalent without requiring numerical descent; the results do not establish that all trajectories have such a smaller companion.

\section{Definitions and principal result}
For an odd integer $a\geq3$ and $b\in\{-1,1\}$, let
\begin{equation}
\T(x)=\begin{cases}x/2,&x\equiv0\pmod 2,\\(ax+b)/2,&x\equiv1\pmod 2.\end{cases}
\label{eq:map}
\end{equation}
This map preserves the positive integers. An \emph{odd step} means an application of the second branch and an \emph{even step} an application of the first; these names refer to the input parity. Let $s_t(x)$ count the odd steps among the first $t$ iterations.

\begin{definition}
A matched-count merger is a triple $(x,y,t)$ with $x,y\in\N_{>0}$, $x\ne y$, $t\geq1$, $\T^t(x)=\T^t(y)$ and $s_t(x)=s_t(y)$. Write $s=s_t(x)$ and $e=t-s$. The merger is primitive if $\T^i(x)\ne\T^i(y)$ for every $0\leq i<t$. Meetings at unequal iteration indices are not considered here.
\end{definition}

Since $a$ is odd, two is a unit modulo $a$. Define $h=\ord_a(2)$, the least positive integer with $a\mid 2^h-1$. Its existence follows from finiteness of the group of units modulo $a$.

\begin{theorem}[Minimum-budget coalescence]\label{thm:main}
For every odd $a\geq3$ and either sign $b$, the minimum even-step count of a matched-count merger is $h=\ord_a(2)$, and this minimum is attained by a primitive merger. At $e=h$:
\begin{enumerate}
\item If $a=3$, primitive mergers exist for every positive odd-step count $s$.
\item If $a\geq5$, every primitive merger satisfies
\begin{equation}
s\leq1+(h+1)\left\lfloor\log_a(2^h-1)\right\rfloor.
\label{eq:bound}
\end{equation}
\end{enumerate}
Consequently, three is the unique odd multiplier greater than one for which the primitive odd-step counts are unbounded at the minimum even-step budget.
\end{theorem}
The bound in \eqref{eq:bound} is uniform in the starting integers but depends on the multiplier. It is not claimed to be sharp. The proof develops an exact classification from which actual maxima may be calculated for particular multipliers.

\section{Finite parity words and coalescence}
Let $w$ be a binary word of length $t$, with one denoting an odd step and zero an even step. Suppose the $s$ ones occur at positions $d_1<\cdots<d_s$, numbered from zero. Define
\begin{equation}
C_w=\sum_{i=1}^{s}a^{s-i}2^{d_i}.
\label{eq:numerator}
\end{equation}
An empty sum is zero. Iterating the two affine branches gives the following elementary identities.

\begin{lemma}[Affine formula and realisability]\label{lem:affine}
Every word $w$ is realised by exactly one residue class modulo $2^t$. For all integers $x$ in that class,
\begin{equation}
\T^t(x)=\frac{a^s x+bC_w}{2^t},\qquad
x\equiv-bC_w(a^s)^{-1}\pmod{2^t}.
\label{eq:affine}
\end{equation}
\end{lemma}
\begin{proof}
The affine formula follows by induction, appending either a division by two or the odd branch. To see uniqueness and existence of the residue class, proceed inductively from the empty word. Suppose a length-$t$ word is realised by one class modulo $2^t$. Its two lifts modulo $2^{t+1}$ have $t$-step images differing by $a^s$, an odd number. They therefore realise opposite next bits. This proves the claim for words of length $t+1$. Finally, the affine numerator must be divisible by $2^t$ and $a^s$ is invertible modulo $2^t$, giving the stated class. Each such class contains arbitrarily large positive integers.
\end{proof}

\begin{lemma}[Equal-count merger criterion]\label{lem:merge}
Let $w\ne v$ have the same length $t$ and odd-step count $s$. They are realised by distinct positive starting integers that merge after $t$ steps if and only if
\begin{equation}
a^s\mid C_v-C_w.
\label{eq:merge}
\end{equation}
For a merger with words $w$ and $v$ starting at $x$ and $y$ respectively,
\begin{equation}
x-y=b\frac{C_v-C_w}{a^s}.
\label{eq:gap}
\end{equation}
\end{lemma}
\begin{proof}
Equate the affine expressions in \eqref{eq:affine}. Necessity follows because $b=\pm1$. Conversely, when \eqref{eq:merge} holds, choose a sufficiently large positive $x$ in the class of $w$ and define $y=x-b(C_v-C_w)/a^s$. Then $y>0$ and the two affine numerators are equal. In particular $y$ satisfies the residue condition for $v$ in Lemma~\ref{lem:affine}. If $C_w=C_v$, their residue classes would coincide, contradicting uniqueness of the word for a given class. Hence $x\ne y$. Identical words cannot merge from distinct starting values since their affine map is injective.
\end{proof}
The criterion is a standard consequence of affine parity-word arithmetic. In particular, Petojevi\'c and Tamura \cite[Proposition~13.43, p.~106]{petojevic2026} give its general residue-system form, with the initial displacement prescribed. In what follows we use this divisibility condition with the displacement left free, and constrain the number of even steps.

\section{The threshold and the shape of primitive mergers}
For the $i$th odd step of $w$, write $d_i=i-1+e_i$, where $e_i$ is the number of preceding even steps. Then
\[
0\leq e_1\leq e_2\leq\cdots\leq e_s\leq e.
\]
Write $e'_i$ and $d'_i$ for the corresponding quantities of $v$.

\begin{lemma}[Minimum even-step count]\label{lem:minimum}
Every matched-count merger has $e\geq h$. The bound is attained by the primitive word pair $10^h$ and $0^h1$, where exponents on bits denote repetition.
\end{lemma}
\begin{proof}
By Lemma~\ref{lem:merge}, the words of a merger are distinct and $a^s\mid C_v-C_w$. They must have $s\geq1$, since there is only one word of a given length with no odd steps. Choose the largest index $j$ for which $d_j\ne d'_j$. Terms in \eqref{eq:numerator} with index greater than $j$ cancel. Dividing the difference by $a^{s-j}$ and reducing modulo $a$ gives
\[
2^{d_j}\equiv2^{d'_j}\pmod a.
\]
Hence $h$ divides $d_j-d'_j=e_j-e'_j$. The latter is nonzero and its absolute value is at most $e$. It follows that $e\geq h$.

For the words $10^h$ and $0^h1$, the numerator difference is $2^h-1$, which is divisible by $a$. Lemma~\ref{lem:merge} gives positive distinct sources. The last bits differ, so the inputs to their last iterations have different parity and cannot be equal. If a meeting had occurred at any earlier synchronised time, determinism would make their penultimate states equal. The merger is therefore primitive.
\end{proof}

\begin{lemma}[Threshold shape]\label{lem:shape}
Up to interchanging the two words, every matched-count merger with $e=h$ consists of a primitive pair with $j$ odd steps followed by a common suffix of $s-j$ odd steps. The primitive pair has the form
\begin{equation}
w=1^j0^h,\qquad v=0^{k_1}1\,0^{k_2-k_1}1\cdots0^{k_j-k_{j-1}}1,
\label{eq:shape}
\end{equation}
where $j\geq1$, $0\leq k_1\leq\cdots\leq k_j=h$ (for $j=1$, $v=0^h1$).
\end{lemma}
\begin{proof}
At the last differing index $j$ in the previous proof, the difference of the preceding even-step counts has absolute value exactly $h$. Interchange the words if necessary so that $e_j=0$ and $e'_j=h$. Monotonicity then forces $e_i=0$ for $i\leq j$ and $e'_i=h$ for $i\geq j$. For $i>j$ the counts agree, so $e_i=h$ there as well. All $h$ zeros of the first word occur between its $j$th and $(j+1)$st ones, or after its last one if $j=s$. The second word uses all its zeros before its $j$th one. Both therefore end in a shared suffix of $s-j$ ones after the indicated cores.

A shared suffix of odd affine branches is injective, so equality at its endpoint implies equality at its beginning. Removing it leaves a merger. The final bits of the cores are different and therefore, by the argument of Lemma~\ref{lem:minimum}, the core merger is primitive. A primitive original merger must have $j=s$. Conversely, any pair of the form \eqref{eq:shape} satisfying the divisibility criterion is primitive because its last bits differ.
\end{proof}

This restriction is considerably stronger than the lower bound on the budget alone. It reduces classification of the primitive mergers to a single sequence of preceding-zero counts. The remaining question is when those counts satisfy the exact integer divisibility condition.

\section{An exact carry classification}\label{sec:carry}
Put
\[
M=\frac{2^h-1}{a}.
\]
For the core pair \eqref{eq:shape} the source-gap coefficient is
\begin{equation}
D=\frac{C_v-C_w}{a^j}=\sum_{i=1}^{j}\frac{2^{i-1}(2^{k_i}-1)}{a^i}.
\label{eq:sourcegap}
\end{equation}
It is strictly positive, because $k_j=h>0$. The sign of $b$ changes the direction of the gap, but not its integrality.

\begin{theorem}[Carry classification]\label{thm:carry}
All primitive matched-count mergers at $e=h$, up to interchanging their words, are precisely the pairs \eqref{eq:shape} obtained as follows. Start with $c_j=M$ and $k_j=h$. For $i=j-1,j-2,\ldots,1$, choose $k_i$ in $[0,k_{i+1}]$ and require
\begin{equation}
c_i=\frac{2^{k_i}-1+2c_{i+1}}{a}\in\Z.
\label{eq:carry}
\end{equation}
Every admissible finite sequence gives a primitive merger, all carries are positive, and $D=c_1$ (with $D=M$ for $j=1$). In particular, the starting values differ by $bc_1$ in the orientation of \eqref{eq:shape}.
\end{theorem}
\begin{proof}
The last term of \eqref{eq:sourcegap} equals $2^{j-1}M/a^{j-1}$. Combining it with the term at index $j-1$ gives
\[
\frac{2^{j-2}(2^{k_{j-1}}-1+2M)}{a^{j-1}}.
\]
All earlier terms have denominators dividing $a^{j-2}$. Integrality of the full sum thus forces $a$ to divide the numerator in parentheses, since $a$ is coprime to two. On making that division, the sum has the same form with its last combined term now of denominator $a^{j-2}$. Repeating proves necessity of each carry condition. Conversely, performing each division in the indicated order reduces the sum exactly to $c_1$, proving sufficiency. For $j=1$ the expression is already $M$.

The initial carry is a positive integer, and if the preceding carry is positive then the numerator in \eqref{eq:carry} is positive. Every integral successor is therefore positive. Lemmas~\ref{lem:merge} and \ref{lem:shape} establish both realisability and primitivity. The source difference follows from \eqref{eq:gap}.
\end{proof}

The classification is algorithmic. At a state $(c,k)$, the available next choices are the integers $\ell\in[0,k]$ satisfying $2^\ell\equiv1-2c\pmod a$. For each such choice, proceed to $((2^\ell-1+2c)/a,\ell)$. Start at $(M,h)$. Each finite path corresponds to one primitive word pair. This rule handles composite multipliers as well as primes; no field structure modulo $a$ is needed.

\section{Why three is exceptional}
For $a=3$, we have $h=2$ and $M=1$. At the initial state the only admissible choice is $k=1$, since $2^k\equiv-1\pmod3$ and $0\leq k\leq2$. This gives $c'=1$, and the same choice remains admissible indefinitely. Thus for every $j\geq1$ the word pair
\begin{equation}
1^j00,\qquad 01^{j-1}01
\label{eq:garner}
\end{equation}
is admissible and primitive, with $D=1$. For $j=1$ the second word is $001$. These are the familiar consecutive-source patterns associated with Garner's work; the recurrence also shows that, at the two-even-step budget, there are no other primitive word pairs for a given $j$.

For larger multipliers the same recurrence applies, but the admissible targets are different. A change of variable makes it possible to establish a bound for every such multiplier.

\begin{proof}[Proof of Theorem~\ref{thm:main} for $a\geq5$]
Set $B=2^h$ and introduce the integer
\[
Q=(a-2)c+1.
\]
The carry operation \eqref{eq:carry}, with choice $k$, becomes
\begin{equation}
Q'=\frac{2Q+(a-2)2^k}{a},\qquad Q'-2^k=\frac2a(Q-2^k).
\label{eq:contract}
\end{equation}
For clarity, the target in this recurrence is $2^k$: the new value lies strictly between the old value and that target unless the old value is already equal to it. The initial value is
\[
Q_0=(a-2)M+1=\left(1-\frac2a\right)B+\frac2a.
\]
Since $a\geq5$ and $B>1$, we have $B/2<Q_0<B$. The available targets are powers of two not exceeding $B$, and they can only stay the same or decrease as the carry process proceeds.

An initial run with target $B$ preserves the strict inequalities $B/2<Q<B$ by \eqref{eq:contract}. At the first lower target, if any, $2^k\leq B/2<Q$. The new $Q$ remains strictly greater than that target, and is strictly less than its previous value. All later targets are nonincreasing, so the strict inequality above the current target persists. Consequently the trajectory of integer carries always satisfies $1<Q<B$ and never reaches a target it is using. This argument includes the possibility that no lower target is selected.

Consider a run of $r$ consecutive operations with the same target $p=2^k$. Iteration of \eqref{eq:contract} yields
\[
a^r(Q_r-p)=2^r(Q_{\mathrm{start}}-p).
\]
All $Q$ values are integers. Coprimality of $a$ and two implies
\[
a^r\mid Q_{\mathrm{start}}-p.
\]
The right-hand difference is nonzero and has absolute value at most $B-1$. Therefore
\[
r\leq \left\lfloor\log_a(B-1)\right\rfloor.
\]
There are at most $h+1$ runs, as the indices of their targets are strictly decreasing between runs and belong to $\{0,\ldots,h\}$. Since $j-1$ carry operations follow the initial carry, we obtain
\[
j-1\leq(h+1)\left\lfloor\log_a(2^h-1)\right\rfloor.
\]
Together with Lemma~\ref{lem:minimum}, Lemma~\ref{lem:shape}, and the construction for three, this proves Theorem~\ref{thm:main}.
\end{proof}

The distinction can now be stated in terms of the geometry of the carries. At three, the initial transformed carry is exactly $Q_0=2$, a permitted target. It is possible to remain at this integer fixed point. For larger odd multipliers, the initial transformed carry is strictly between the two largest targets. The monotonicity constraint on the target prevents the process from ever attaining a fixed point. Integers cannot contract towards a fixed target indefinitely without reaching it. The divisibility argument above quantifies that obstruction.

\section{Sharper length bounds and repeated targets}\label{sec:bounds}
The preceding bound allows a separate maximal run at every target. The length of a run is, however, constrained by the divisibility accumulated in earlier steps. Tracking the binary valuation of the transformed carry separates its evolution into two phases and yields a bound linear in $h$.

\begin{theorem}[Two-phase bound]\label{thm:linear}
Let $a\geq5$ be odd, $h=\ord_a(2)$, $B=2^h$, and choose nonnegative integers $A,C$ such that
\[
 B\leq a2^{A+1},\qquad 3^{C+1}(B-1)<(a+1)^{C+1}(a-1).
\]
Then every primitive matched-count merger with $e=h$ satisfies $s\leq1+A+C$.
\end{theorem}
\begin{proof}
Use the transformed carries $Q$ of \eqref{eq:contract}. Their initial value is $B-2M$, hence even, and all carry states satisfy $a-1\leq Q<B$. If the current target $p=2^k$ has $k>v_2(Q)=r$, then $Q-p$ has valuation $r$. Equation \eqref{eq:contract} implies $v_2(Q'-p)=r+1$ and therefore $2^{r+1}\mid Q'$. Moreover, $a\mid Q-p$ and $2^r\mid Q-p$ imply $a2^r\leq |Q-p|<B$. Thus, starting with valuation at least one, at most $A$ steps of this type can occur consecutively.

At the first step with $k\leq v_2(Q)$, the target divides $Q$. The case $p=B$ is impossible as $0<Q<B$, so the monotone-target argument in the preceding proof gives $Q>p$. Since $a$ is odd, the carry equation implies $Q=p(1+az)$ for an integer $z\geq1$, and $Q'=p(1+2z)$. Consequently
\[
 (a+1)Q'\leq3Q,
\]
by expanding both sides and using $(a-2)(z-1)\geq0$. Also $p\mid Q'$, so every subsequent target, which divides $p$, divides the corresponding carry. All subsequent steps are of this second type. After $L$ such steps we have $(a+1)^L(a-1)\leq 3^L(B-1)$, which forces $L\leq C$. There are $s-1$ carry steps in total; the result follows.
\end{proof}
For example one may take $A=\lfloor\log_2(B/a)\rfloor$ and $C=\lfloor\log_{(a+1)/3}((B-1)/(a-1))\rfloor$. The resulting bound grows at most linearly in $h$. The integer formulation of Theorem~\ref{thm:linear} avoids the need to evaluate logarithms.

\begin{corollary}[Exact persistence at the largest target]\label{cor:repeat}
At the minimum budget $h$, the initial carry $M=(2^h-1)/a$ admits $r$ successive choices of $k=h$ if and only if $a^{r+1}\mid2^h-1$. Each such choice sequence yields a primitive merger with $r+1$ odd steps.
\end{corollary}
\begin{proof}
When the target stays at $2^h$, the carry recursion is $c'=M+2c/a$, so after $r$ steps the carry equals $M\sum_{i=0}^r(2/a)^i$. Multiplying by $a^r$, the sum in the numerator is congruent to $2^r$ modulo $a$. In fact this sum is coprime to $a$, hence to $a^r$. Integrality is equivalent to $a^r\mid M$, which also ensures integrality of every earlier carry. The classification gives the stated primitive merger.
\end{proof}
The divisibility condition is valid for composite $a$ as well as prime $a$. In particular if $a^2\nmid2^h-1$, the initial largest-target choice cannot be made at all.

\section{Consequences and examples}
\begin{corollary}[Mersenne multipliers]\label{cor:mersenne}
For $a=2^m-1$, $m\geq3$, the only possible primitive odd-step count at the minimum even-step budget is one.
\end{corollary}
\begin{proof}
Here $h=m$: for $0<d<m$, $0<2^d-1<a$, so $a$ cannot divide $2^d-1$. Hence $M=1$. An additional carry requires $2^k\equiv-1\pmod a$ for $0\leq k\leq m$. For $k<m$ the positive powers are at most $2^{m-1}<a-1$, and $2^m\equiv1\pmod a$. No such choice exists. The initial carry gives the one-odd-step primitive pair.
\end{proof}

For $a=5$, $h=4$ and $M=3$, so an additional carry would require $2^k\equiv-5\equiv0\pmod5$, which is impossible. For $a=9$, $h=6$ and $M=7$; the first choice is $k=5$, yielding $c=5$, and no further choice is possible because $1-2c\equiv0\pmod9$. The same criterion calculates the entries of Table~\ref{tab:opening}. Unlike the universal bound, these calculations give exact maxima for the selected multipliers.

\begin{corollary}[A single carry chain in the nonexceptional case]\label{cor:chain}
If $a^2\nmid 2^h-1$, the carry classification at the minimum budget is a single chain, possibly empty after its initial state. Let $K$ be its maximum primitive odd-step count, allowing $K=\infty$ for $a=3$. For fixed $s\geq1$ and $e=h$, the number of unordered distinct parity-word pairs satisfying \eqref{eq:merge} is $\min(s,K)$.
\end{corollary}
\begin{proof}
The hypothesis says that $M\not\equiv0\pmod a$. The first additional carry cannot use $k=0$ or $k=h$, since either choice would require $a\mid2M$. For $1\leq k<h$ the residues of the powers of two are distinct, so at most one first choice is available. Once it is selected, the permitted indices all belong to $[0,h-1]$, again giving at most one choice at each stage. Thus precisely one primitive pair is produced for each admissible length $j$ from one up to $K$. By Lemma~\ref{lem:shape}, at odd count $s$ each is extended by the common suffix $1^{s-j}$ and every collision arises this way. Pairs for different $j$ are distinct, since the last differing odd-position index is $j$. This gives the claimed number. The result counts unordered word pairs, not individual integers or collision classes.
\end{proof}

The case $a^2\mid2^h-1$ need not have a single chain at the initial state, but Theorem~\ref{thm:main} and the carry classification remain valid without change.

\subsection{The direction of coalescence}
Although the minimum-budget classification is identical for the two signs of $b$, the source ordering need not be. In the orientation of \eqref{eq:shape}, $D>0$, so $x-y=bD$. For the positive sign the source following $1^j0^h$ is the larger; for the negative sign it is the smaller.

For $a=3$, $D=1$. The word $1^j00$ has noncontracting multiplicative coefficients at all prefixes precisely when $j\geq4$, since its smallest coefficient after the initial growing run is $(3/2)^j/4$ and $(3/2)^3<4<(3/2)^4$. When $b=1$ every nonempty prefix also has a nonnegative additive term. A sufficiently large positive start following this word, or indeed any positive start realising it when $j\geq4$, has not descended below its initial value before the merger. Yet its future is shared with its immediate predecessor. The observation illustrates the role of coalescence in a least-counterexample argument, but does not show that every candidate counterexample must have one of these words. For $b=-1$ the source-ordering argument reverses, so the same primitive pattern cannot give the same smaller-source certificate.

\section{Beyond the minimum budget: a repeatable merger construction}
The distinction in Theorem~\ref{thm:main} is an extremal one. Is the multiplier three the only multiplier capable of sustaining arbitrarily many odd steps before a first matched-count meeting at any fixed budget? The answer is no. The following sufficient condition explains how the threshold restriction can fail at larger budgets.

For convenience encode a parity word of $s$ odd steps and $e$ even steps by the reverse list $W=(w_1,\ldots,w_s)$ of preceding even-step counts, so $e\geq w_1\geq\cdots\geq w_s\geq0$. Its numerator is
\[
 N_a(W)=\sum_{i=1}^s a^{i-1}2^{s-i+w_i}.
\]
This is precisely $C_w$ in \eqref{eq:numerator}, read backwards. In particular, if $W,V$ have the same length and $a^s\mid N_a(W)-N_a(V)$, they satisfy the merger criterion. If $w_1=e$ and $v_1<e$, their last parity bits differ and the resulting merger is primitive.

\begin{theorem}[Fixed-budget extension]\label{thm:pump}
Let $W,V$ be nonincreasing lists of equal positive length $s$ in $[0,e]$, with $w_1=e$, $v_1<e$, and $N_a(W)-N_a(V)=a^s c$ for a nonzero integer $c$. Suppose $u,v\geq0$ are at most the respective final entries and
\[
2^u-2^v=(a-2)c.
\]
Then appending $n$ copies of $u$ and $v$ respectively yields primitive matched-count mergers at even budget $e$ with $s+n$ odd steps, for every $n\geq0$ and either sign $b$.
\end{theorem}
\begin{proof}
Appending a single entry $u$ transforms the numerator by $N_a(Wu)=2N_a(W)+a^s2^u$. Hence the new difference equals $a^s(2c+2^u-2^v)=a^{s+1}c$. The appended entries preserve the order conditions, and induction gives the same source-gap coefficient at every length. The first entries are unchanged, so the last parity bits still differ. Lemma~\ref{lem:merge} and determinism give positive distinct sources and primitivity for each $n$.
\end{proof}

\begin{table}[htbp]
\centering\caption{Verified examples of fixed-budget extension beyond the minimum. Each row gives a base odd count $s$ and an unbounded family of lengths $s+n$ at the indicated even budget; these are sufficient budgets, not claimed to be the smallest such budgets.}\label{tab:pump}
\begin{tabular}{rrrrrr}\toprule
$a$ & $e$ & $s$ & $c$ & $u$ & $v$\\\midrule
5&8&6&$-1$&0&2\\
7&17&7&$-3$&0&4\\
9&13&5&$-1$&0&3\\
11&24&9&$-7$&0&6\\
17&26&9&$-1$&0&4\\
23&39&11&$-3$&0&6\\
33&37&10&$-1$&0&5\\\bottomrule
\end{tabular}
\end{table}

The base lists for the rows of Table~\ref{tab:pump} are given below, in the same order. These data specify the constructions completely; direct substitution in $N_a$ checks the base equalities.
\begin{align*}
5:\quad W&=(8,1,1,0,0,0),& V&=(4,3,3,3,3,2),\\
7:\quad W&=(17,3,0,0,0,0,0),& V&=(14,10,9,8,8,7,4),\\
9:\quad W&=(13,0,0,0,0),& V&=(7,7,7,6,3),\\
11:\quad W&=(24,1,0,0,0,0,0,0,0),& V&=(14,13,12,10,9,8,8,7,6),\\
17:\quad W&=(26,3,1,1,0,0,0,0,0),& V&=(18,15,14,12,7,7,5,5,4),\\
23:\quad W&=(39,24,3,1,0,0,0,0,0,0,0),& V&=(17,17,16,15,13,12,11,10,10,7,6),\\
33:\quad W&=(37,34,23,1,0,0,0,0,0,0),& V&=(27,15,15,15,12,12,12,9,6,5).
\end{align*}
For $a=5$ this is a particularly simple illustration: four pure halvings suffice for a first matched-count meeting but permit only one odd step at that minimum. With eight pure halvings, the base pair above permits six odd steps and the extension rule permits any number beyond six. Thus it is the combination of multiplier and minimum budget that is exceptional, not the unrestricted existence of long mergers.

\section{Computational illustration and formal verification}
The exact classification makes it possible to enumerate the primitive word pairs at the minimum budget for any given larger odd multiplier. The calculation starts at $(M,h)$ and branches over precisely those integers $\ell\in[0,k]$ for which $a\mid 2^\ell-1+2c$. The bound in Theorem~\ref{thm:main} ensures termination. Enumeration for the 998 odd multipliers between 5 and 1999 inclusive gives a largest primitive odd-step count of six, attained at $a=1277$. This is a finite observation, not a bound on all multipliers; its interest lies in the difference between the observed maxima and the estimates obtained in the proof. The exact integer procedure accompanying the paper permits the enumeration and the entries in Table~\ref{tab:opening} to be reproduced.

The principal arithmetic arguments are formalised in Lean 4.19.0. The core development defines the shortcut map, operation counts and primitive mergers, and establishes the connection between the affine word representation and actual positive integer trajectories in both directions. It proves the threshold, the carry classification, the unbounded multiplier-three construction and the bounds for larger multipliers. It also covers the Mersenne case, the single-chain enumeration, source ordering, the largest-target divisibility criterion and the fixed-budget extension with its seven example families. The principal length bound is proved both in an integer formulation and in the logarithmic form of \eqref{eq:bound}. The equivalence between a prescribed word and its residue class, the uniqueness of the word for a given start, and the exact value of the final carry are also formalised.

The formal development comprises 184 theorem and lemma declarations in four Lean modules. The core module uses Lean's standard library; the auxiliary modules use Mathlib 4.19.0 for multiplicative order, logarithms and the remaining word-level correspondences. All declarations were compiled and audited for axiom dependencies. These are confined to propositional extensionality, classical choice and quotient soundness; no proofs are admitted. Table~\ref{tab:leanmap} relates each numbered theorem, lemma and corollary to the relevant declarations. Words are encoded by their reverse lists of preceding even-step counts, rather than by binary strings. Some statements in the paper correspond to a combination of declarations in this representation. The contextual consequences of published density theorems and the finite numerical enumeration are not separate Lean theorems.

\begin{table}[htbp]
\centering
\small
\caption{Correspondence between the statements of the paper and the formal development, in the namespace \texttt{CollatzAudit}. Each row lists the principal declarations for that statement.}
\label{tab:leanmap}
\begin{tabular}{@{}p{.29\linewidth}p{.66\linewidth}@{}}\toprule
Statement & Lean declarations\\\midrule
Theorem~\ref{thm:main} & \texttt{minimum\textunderscore order\textunderscore exists}, \texttt{main\textunderscore minimum}, \texttt{main\textunderscore sharp}, \texttt{main\textunderscore three}, \texttt{main\textunderscore larger\textunderscore log}\\
Lemma~\ref{lem:affine} & \texttt{trace\textunderscore affine}, \texttt{affine\textunderscore trace}, \texttt{trace\textunderscore iter}, \texttt{trace\textunderscore residue\textunderscore class}, \texttt{trace\textunderscore word\textunderscore unique}\\
Lemma~\ref{lem:merge} & \texttt{exact\textunderscore word\textunderscore merger}, \texttt{trace\textunderscore merge\textunderscore dvd}, \texttt{source\textunderscore displacement}\\
Lemma~\ref{lem:minimum} & \texttt{main\textunderscore minimum}, \texttt{main\textunderscore sharp}\\
Lemma~\ref{lem:shape} & \texttt{primitive\textunderscore shape}, \texttt{all\textunderscore collision\textunderscore codes}, \texttt{trace\textunderscore same\textunderscore head\textunderscore not\textunderscore primitive}\\
Theorem~\ref{thm:carry} & \texttt{core\textunderscore carry\textunderscore iff}, \texttt{carry\textunderscore final\textunderscore value}, \texttt{core\textunderscore final\textunderscore gap}, \texttt{code\textunderscore collision}, \texttt{source\textunderscore displacement}\\
Theorem~\ref{thm:linear} & \texttt{main\textunderscore larger\textunderscore linear}\\
Corollary~\ref{cor:repeat} & \texttt{repeat\textunderscore largest\textunderscore iff}, \texttt{repeated\textunderscore largest\textunderscore actual}\\
Corollary~\ref{cor:mersenne} & \texttt{mersenne\textunderscore only\textunderscore one}, \texttt{mersenne\textunderscore sharp}\\
Corollary~\ref{cor:chain} & \texttt{nonexceptional\textunderscore unique}, \texttt{finite\textunderscore maximum\textunderscore exists}, \texttt{count\textunderscore finite\textunderscore K}, \texttt{count\textunderscore three}\\
Theorem~\ref{thm:pump} & \texttt{fixed\textunderscore pumping}\\\bottomrule
\end{tabular}
\end{table}

\section{Relationship to prior work}\label{sec:prior}
The classification brings together two strands of Collatz research: the structure of trajectories with equal operation counts, and arithmetic distinctions between different multipliers. Neither the affine representation nor the existence of the classical multiplier-three families is particular to the present analysis. Garner's work \cite{garner1985} and the subsequent investigations of Gao, Elia and Tucker, and LaDue \cite{gao1993,elia2015,ladue2018} concern patterns of equal height and shared futures. Elia and Tucker's counterexamples to the proposed unrestricted classification illustrate why a constraint on the parity words matters. The restriction here is to first synchronous meetings with the minimum number of pure halvings, and does not classify all consecutive integers of equal height.

The affine arithmetic also appears in the study of rational cycles. Halbeisen and Hungerb\"uhler \cite{halbeisen1997}, in Lemmas~2 and~4, give the affine representation for multiplier three and establish an ordering of additive numerators in terms of the dominance of cumulative odd counts. Their optimisation over cyclic shifts yields information about the minima and lengths of cycles. Here it is the comparison of two words with a common endpoint, rather than of rotations of a cyclic word, that determines the permitted displacement. The extremal even-step constraint then reduces the two-word problem to the single carry recurrence of Theorem~\ref{thm:carry}.

Petojevi\'c and Tamura \cite{petojevic2026} place balanced coalescence in a more general residue-class framework. Their maps use coprime base $\ell$ and multiplier $m$, with additive residues $r_j$ making each branch integral. The map in \eqref{eq:map} is the binary specialisation $(\ell,m;r_0,r_1)=(2,a;0,b)$. Their balanced coalescence observable is the one considered here: equality of the iterates and of the accumulated nonzero-branch counts at a common time. Once two trajectories meet, their difference in accumulated counts cannot change, so the first synchronous meeting of an eventually balanced pair is already balanced.

In particular, Proposition~13.43 of \cite{petojevic2026} characterises balanced mergers for a prescribed displacement $c$ through $m^s c=A_w-A_v$, where
\[
 A_w=\sum_{i:w_i\ne0}r_{w_i}\ell^{i-1}m^{q_{>i}}
\]
and $q_{>i}$ counts the nonzero branches after position $i$. In the binary specialisation $A_w=bC_w$ (with positions numbered from zero in $C_w$), giving precisely the criterion in Lemma~\ref{lem:merge} with the displacement left free. Their affine relation chain (Lemmas~13.2--13.4), absorption estimates (Theorems~13.19 and~13.49), finite reachability criterion (Theorem~13.38) and lattice of almost-surely coalescing shifts (Theorem~13.46) address when balanced meetings occur and how the waiting time is distributed. Said Duran \cite[Corollary~C]{duran2026} establishes density-one balanced coalescence for adjacent starts of the ordinary map, and Leen \cite[Theorems~2.11 and~7.3]{leen2026} provides survival estimates and an admissible-offset theorem. These results describe the prevalence and timing of coalescence. They do not require minimising the number of pure halvings.

The distinction between the two questions becomes especially useful when varying the multiplier. The negative-drift condition for the binary specialisation is $a<4$, so that the probabilistic results requiring negative drift cover only $a=3$ among odd multipliers greater than one. The algebraic classification presented here imposes no drift assumption. It compares the familiar case with the positive-drift maps at precisely the least budget that permits a merger. A related optimisation of total shortcut time for a prescribed displacement, with multiplier three fixed, is considered in \cite{mahler2026}; minimising $t$ at fixed displacement is different from minimising $e=t-s$ when both the displacement and odd count may vary.

\subsection{The arithmetic of the minimum budget}
Multiplicative order occurs in the work of Franco and Pomerance \cite{franco1995} and M\"uller \cite{muller2009} on the generalised $ax+1$ problem and Crandall's conjecture. The latter conjecture asserts that for each odd multiplier $a>3$ there is a positive starting value whose orbit avoids one. For $h=\ord_a(2)$, their generalised Wieferich condition is $\gcd(a,M)>1$, where $M=(2^h-1)/a$. Franco and Pomerance's Proposition~3 and Theorem~4 (M\"uller's S\"atze~1 and~2) establish, respectively, that the set of starts reaching one has density zero for such multipliers and that such multipliers themselves have relative density one among the odd integers. In the generalised Wieferich case, apart from the initial value one itself, the only odd values reaching one are $(2^{vh}-1)/a$ for $v\geq1$. These are multiples of $M$, and cannot be reached from an earlier odd operation followed by halvings, since $ax+1$ is coprime to $a$. Their Theorem~5 (M\"uller's Satz~3) also establishes that for each fixed positive integer $m$, almost every odd multiplier satisfies $m\mid h$.

In the coalescence problem the same quotient has a different interpretation. It gives the initial carry and the absolute difference between the starting values of the one-odd-step merger at the minimum budget. The cited density results therefore imply that this difference shares a nontrivial factor with the multiplier for almost every odd multiplier, and that for each fixed $m$ the minimum budget is divisible by $m$ for almost every odd multiplier. For composite $a$, the generalised Wieferich condition $\gcd(a,M)>1$ should be distinguished from $a\mid M$, equivalently $a^2\mid2^h-1$. The latter determines whether the initial carry can branch at the two extreme indices. For example, for M\"uller's multiplier $a=21$ (p.~125), $h=6$ and $M=3$. The generalised Wieferich condition holds, but $21\nmid M$, so Corollary~\ref{cor:chain} applies. The connection illustrates how the same arithmetic quantity arises both in restrictions on reaching one and in the classification of two trajectories acquiring a shared future.

\section{Discussion and conclusion}
The minimum even-step budget is determined by a familiar modular invariant, but the budget alone does not determine how the trajectories can behave before meeting. The threshold shape lemma constrains the relative positions of the odd steps, and the carry classification then makes the remaining condition explicit. It is possible to have a sequence of positive integer carries of arbitrary length at the minimum budget for multiplier three because the transformed carry can remain at the admissible target two. For the larger multipliers the target cannot be attained, and the contraction and divisibility properties limit the number of steps. The distinction holds for both signs of the additive constant, although the sign affects which source is larger.

What this tells us about Collatz is more limited than a convergence theorem, but it is a useful distinction. The existence of a common future with a smaller starting value provides a certificate of convergence conditional on convergence of the smaller value; it need not involve any prior numerical descent of the larger trajectory. The primitive word pairs in the multiplier-three case exhibit this property even with a long initial growing run. The theorem does not establish that every positive integer realises one of these words or can reach such a pair. In addition, the fixed-budget extension shows why the uniqueness result should not be extrapolated to coalescence without the extremal constraint: larger multipliers can sustain arbitrary odd counts at some higher fixed budgets. It is the combination of the arithmetic of the multiplier and the minimum budget that produces the dichotomy.

The classification suggests two questions. The first is whether the maximum primitive odd count at the minimum budget admits a substantially tighter bound, possibly one independent of $a$ for $a\geq5$. The finite enumeration provides some motivation for this question but not evidence sufficient to answer it in general. The second concerns how the classification changes as the budget is increased above $h$. The extension criterion provides a sufficient condition for unbounded length at a fixed budget. A characterisation of when that condition, or another mechanism, becomes available would help distinguish the constraints imposed by arithmetic from those imposed by the choice of budget.

\section*{Use of generative AI and reproducibility}
ChatGPT (OpenAI) was used extensively in the development of this research, including the formulation and exploration of conjectures, construction of mathematical arguments, Lean formalisation, computational checks and preparation of parts of the manuscript. The author initiated the concepts for exploration and the ideas around trajectories and exploring alternative values for multiplicative forms to better understand the nature of the Collatz system.  Subsequent direction of the theorems, lemmas and approach was by the author; ChatGPT undertook the majority of the proof and subsequent formalism in Lean.  The formal proof development consists of \texttt{CarryAudit\textunderscore v6.lean}, \texttt{OrderExistence.lean}, \texttt{Paper1Publication.lean} and \texttt{PublicationWord.lean}, with the Lean 4.19.0 toolchain and Mathlib 4.19.0. The proof sources, dependency information, verification logs and rebuild instructions form the associated reproducibility materials. The analytical arguments are provided in the paper, and the formalisation provides a further means of checking the stated results.

\section*{Appendix 1: Supplementary material}

The Lean formalisation, proof verification report
and a non-specialist guide to the main results
are available as ancillary files accompanying
this article on arXiv.

\newpage
\section*{Appendix 2: an accessible guide to these results}
Because the Collatz conjecture is a fundamentally simple construct and of wider interest to people, this appendix provides a more general introduction to what this paper is about and what it contributes.

Take any positive whole number. If it is even, divide it by two. If it is odd, multiply it by three and add one. Keep going. The Collatz conjecture says that, whatever number you choose, you will eventually reach one. It is easy to try, but surprisingly difficult to prove.

A natural way to approach the problem is to ask whether every number's trajectory eventually becomes smaller than the number we started with. If this were true for every number greater than one, the conjecture would follow: repeatedly finding a smaller number must eventually bring us to one. But this is not the only way to make progress. Two sequences may meet, and from that moment their futures are identical. If the sequence starting at a large number joins the sequence of a smaller number, we only need to understand the smaller number's future. The large number need not itself have become small before that meeting.  This is one angle that this paper investigates.

For convenience, the paper combines the odd operation with the halving that necessarily follows it. Thus an odd step sends $n$ to $(3n+1)/2$, and an even step sends it to $n/2$. We call the latter a \emph{pure halving}; it does not include the division performed within an odd step. This is the shortcut version of Collatz, with the same convergence question.

Consider the starts 14 and 15:
\begin{center}
\begin{tabular}{@{}r*{7}{r}@{}}\toprule
Step&0&1&2&3&4&5&6\\\midrule
Start 14&14&7&11&17&26&13&20\\
Start 15&15&23&35&53&80&40&20\\\bottomrule
\end{tabular}
\end{center}
They meet at 20, even though the sequence from 15 has remained above 15 throughout. Since 14 reaches one, so must 15. More interestingly, each sequence has used exactly four odd steps and two pure halvings before they meet, although in different orders. This is an instance of \emph{matched-count coalescence}.

Suppose the conjecture were false, and consider the smallest starting number that never reaches one. It could not join the future of any smaller starting number, since by definition every smaller number does reach one. This gives us a potentially useful alternative to trying to force a numerical descent. Can we understand what makes trajectories join, and ultimately show that every number has a smaller companion? The paper does not establish that last step. Instead, it investigates a particular structure of mergers which emerged from this line of enquiry.
\section{Why compare three with other multipliers?}
The number three appears in the original rule, but it is not obvious which of its properties are essential. Are there characteristics of three that mean the mathematics of the sequences are substantially different from those of other related sequences?  This is the other question we investigated.  We therefore compare three with five, seven, nine and every other odd multiplier. For a multiplier $a$, the odd step is $(an+1)/2$, while the even step is unchanged. The mathematical results also hold with subtraction of one instead of addition, although the smaller-companion interpretation changes sign.

We ask two questions. First, what is the smallest number of pure halvings that permits two different starting numbers to meet after the same number of odd and even steps? Second, with that budget fixed at its minimum, can there be mergers preceded by arbitrarily many odd steps? We count only the \emph{first synchronous meeting}, so that a long shared tail after the meeting cannot make a short merger look long.
\section{The result}
\begin{center}
\begin{tabular}{@{}rrl@{}}\toprule
Multiplier & Minimum pure halvings & Possible odd steps at that budget\\\midrule
3&2&Unbounded\\
5&4&At most 1\\
7&3&At most 1\\
9&6&At most 2\\
11&10&At most 2\\
13&12&At most 2\\\bottomrule
\end{tabular}
\end{center}
For three, there is a matched first merger with just two pure halvings for \emph{every} positive number of odd steps. The starts will generally be different for different lengths. For every larger odd multiplier, the number of odd steps is bounded at its own minimum pure-halving budget. This is a theorem about all odd multipliers, not a pattern inferred from the table. The paper also gives an exact way to classify the permitted pairs of step sequences, and bounds on their maximum length.

The minimum budget itself has a surprisingly familiar description. It is the first positive exponent $h$ for which $2^h$ leaves remainder one when divided by $a$. Mathematicians call this the multiplicative order of two modulo $a$:
\[
 h=\operatorname{ord}_a(2),\qquad 2^h\equiv1\pmod a.
\]
For three, $2^2=4$ leaves remainder one; for five, the powers $2,4,8,16$ leave remainders $2,4,3,1$, so the minimum is four. For seven, $2^3=8$ gives a remainder of one, so three pure halvings suffice.
\section{How the proof works}
\textbf{1. Turn a trajectory into an expression.} Once the order of the odd and even steps has been specified, the sequence of operations is just a linear calculation. If there are $s$ odd steps and $e$ pure halvings, the final value can be written as
\[
 \frac{a^s x+C}{2^{s+e}},
\]
where $x$ is the starting value and $C$ is an integer determined by the order of the operations. Two different orders have the same multiplier of $x$, but generally have different constants. For two words with constants $C_1,C_2$ to meet, the starting values must satisfy
\[
 a^s(x-y)=C_2-C_1.
\]
This is a strong arithmetic condition: the difference between the constants must be divisible by $a^s$. The paper establishes that, for the appropriate words, the divisibility test is sufficient as well as necessary: genuine positive integer starts can be chosen to realise them. Thus it is possible to study the structure of the words instead of searching through ever larger starting values.

\textbf{2. The last odd step reveals the minimum budget.} Reduce the equality of the two constants modulo $a$ (that is, compare remainders after division by $a$). Contributions multiplied by $a$ disappear. The surviving contribution depends on the number of pure halvings before the final odd step. If two words differ there, the two corresponding powers of two must give the same remainder modulo $a$. Such a coincidence cannot happen between different exponents less than $h$; it first becomes possible at exponents zero and $h$. If the final odd steps occur in the same position, the common final portion can be removed. The argument can then be applied to the earlier words. This is why no distinct matched merger can use fewer than $h$ pure halvings, and why at exactly $h$ the two words have a very restricted shape. The paper proves that the bound is attainable with a single odd step.

\textbf{3. Reduce the remaining question to a carry process.} At the minimum budget, the two words must have a particular form: one has all its odd steps followed by its pure halvings, while the other uses all of its pure halvings before its final odd step. The remaining choices can be tested by a recurrence. Start with
\[
 c=M=\frac{2^h-1}{a}.
\]
Choose a power of two, $2^k$, with $0\le k\le h$, and calculate the next carry
\[
 c'=\frac{2^k-1+2c}{a}.
\]
It must be a positive integer; if it is not, that choice cannot describe a merger. At each subsequent step the chosen exponent $k$ cannot increase. Each valid extra carry corresponds to an extra odd operation in the primitive merger. The proof shows that this test captures all such minimum-budget primitive pairs.

For three, $h=2$ and $M=1$. Choose $k=1$:
\[
 c'=\frac{2-1+2\times1}{3}=1.
\]
We are back where we started. The same legal choice can be repeated indefinitely. This simple fixed point is the source of the unbounded family. By contrast, for five, $h=4$ and $M=3$; no $2^k$ with $0\le k\le4$ makes $(2^k+5)/5$ an integer. The carry process stops immediately, and only the one-odd-step merger is possible.

\textbf{4. Show that no larger multiplier can have an infinite carry process.} Rather than deal separately with every odd multiplier, change variables to $Q=(a-2)c+1$. The carry rule becomes
\[
 Q'-2^k=\frac{2}{a}(Q-2^k).
\]
This says that the distance from the integer $Q$ to the chosen power of two is multiplied by $2/a$ at every step. As $a>2$, it contracts. For three, $Q$ can sit exactly at the target two, so no further contraction is needed. For larger odd multipliers, the initial $Q$ lies strictly between the two largest permissible powers of two, $2^{h-1}$ and $2^h$. Repeating the largest target keeps it strictly between them. Moving to a smaller target puts $Q$ strictly above that target, and all later targets are no larger. It can never land exactly on the target. There are only finitely many targets, and the nonzero integer distances cannot keep shrinking indefinitely. More precisely, $r$ repetitions of a target require the initial distance to be divisible by $a^r$. This gives a finite bound on $r$ and hence on the total length. The argument works for all odd $a\ge5$.
\section{What does this tell us about Collatz?}
The fact that three is exceptional is mathematically interesting because it isolates an exact arithmetic property, rather than merely observing that trajectories for three tend to shrink while those for larger multipliers tend to grow. It tells us that at the cheapest possible merger budget, the ordinary Collatz multiplier can sustain arbitrarily long matched growth patterns before merging. Moreover, for the addition-of-one rule the special primitive word pairs at three can be realised by adjacent starts: the larger start acquires a common future with the smaller one. Some such mergers occur before the larger trajectory has ever fallen below its starting value, as in the example of 14 and 15.

There are two qualifications. First, if the minimum budget is relaxed, some larger multipliers also have unbounded families of primitive mergers. The special property is about the \emph{minimum} budget, not coalescence in general. Secondly, existence of arbitrarily long merging pairs does not mean that every starting number belongs to such a pair. To prove Collatz using the smaller-companion idea, we would need a universal result ruling out the least counterexample's failure to merge. The classification describes an exact mechanism for that to happen; it does not prove that the mechanism is unavoidable.
\\
\\
\textbf{Summary:} By examining the minimum number of halvings needed for two trajectories to meet, we identify a precise arithmetic distinction between multiplier three and every larger odd multiplier; three is a special case. Under this constraint, three alone permits arbitrarily long sequences of odd operations before a first meeting. The analysis also provides a concrete mechanism by which two trajectories can acquire a common future, without requiring the larger trajectory first to fall below its starting value.

\end{document}